\documentclass[11pt,letterpaper]{article}
\usepackage[margin=1in]{geometry}
\usepackage{amsmath,amssymb,amsthm,booktabs}
\usepackage{xcolor}
\usepackage{hyperref}
\hypersetup{colorlinks=true,linkcolor=black,citecolor=black,urlcolor=black,
 pdftitle={The maximum size of a two-distance set in dimension 23},
 pdfauthor={Chin-Yen Lee and Wei-Hsuan Yu}}
\newtheorem{theorem}{Theorem}[section]
\newtheorem{lemma}[theorem]{Lemma}
\newtheorem{proposition}[theorem]{Proposition}
\newtheorem{corollary}[theorem]{Corollary}

\begin{document}
\title{The maximum size of a two-distance set in dimension 23}
\author{Chin-Yen Lee\qquad Wei-Hsuan Yu\thanks{Corresponding author.\\
Email addresses: \texttt{109281001@cc.ncu.edu.tw} (Chin-Yen Lee),
\texttt{whyu@math.ncu.edu.tw} (Wei-Hsuan Yu).}\\[6pt]
\small Department of Mathematics, National Central University,\\
\small Taoyuan, 320317, Taiwan}
\date{}
\maketitle
\begin{abstract}
We prove that every two-distance set in the twenty-three-dimensional Euclidean
space has at most 277 points. The construction of Ge, Koolen, and Munemasa
attains this bound. The upper bound follows from an arithmetic obstruction
for integral squared distances, combined with the Larman--Rogers--Seidel
theorem. We also obtain necessary binary rank conditions for extremal
configurations. Together with a theorem of Yi, the result determines the
maximum size of an isosceles set in $\mathbb R^{23}$ as 278.
\end{abstract}


\clearpage
\section{Introduction}\label{sec:introduction}

Two-distance sets lie at the meeting point of extremal geometry and algebraic
combinatorics: a simple restriction on pairwise distances can force a highly
structured configuration. A central problem is to determine how many points
can lie in a given Euclidean space when only two distances are allowed.

For a finite set $X\subset\mathbb R^d$, write
\[
 D(X)=\{\|x-y\|^2:x,y\in X,\ x\ne y\}.
\]
We call $X$ a two-distance set when $|D(X)|\le2$, and put
\[
 g(d)=\max\{|X|:X\subset\mathbb R^d,\ |D(X)|\le2\}.
\]

Throughout this paper, the elements of $D(X)$ are squared distances.

The midpoints of the edges of a regular $d$-simplex provide a natural
construction with $\binom{d+1}{2}$ points for $d\ge2$. Together with
the general upper bound of Blokhuis~\cite{Blokhuis}, this gives
\[
 \binom{d+1}{2}\le g(d)\le\binom{d+2}{2}.
\]
Determining the exact value requires understanding when a configuration
can be larger than the simplex construction, and by how much.

The early development of the subject already involved both extremal size
and geometric classification. Kelly's 1947 solution~\cite{Kelly} to a
planar isosceles-set problem posed by Erd\H{o}s in 1946~\cite{Erdos}
yielded $g(2)=5$, attained by the vertices of a regular pentagon.
Croft~\cite{Croft} proved $g(3)=6$ in 1962 by excluding a seven-point
two-distance set in $\mathbb R^3$.
Einhorn and Schoenberg~\cite{EinhornSchoenbergI,EinhornSchoenbergII}
subsequently gave a systematic treatment of two-distance sets in 1966.
In dimension three, their results include the same maximum and a full
classification, up to similarity, of the five- and six-point sets.
There are six classes of six-point sets: the vertices of a regular
octahedron, the vertices of a triangular prism with square lateral faces,
and four types obtained by selecting six vertices of a regular icosahedron.
There are also 27 classes of five-point sets, of which only the regular
pentagon is planar.

In 1997, Lison\v{e}k~\cite[Theorems~4.3--4.5]{Lisonek} combined graph
enumeration with exact Euclidean embeddability tests to complete the
classification of maximum two-distance sets in dimensions at most seven.
In particular, he proved
\[
 g(4)=10,\qquad g(5)=16,\qquad g(6)=27,\qquad g(7)=29,
\]
with a unique extremal configuration up to similarity in each of these
four dimensions. He also constructed a 45-point two-distance set in
$\mathbb R^8$, attaining Blokhuis's upper bound
$45=\binom{10}{2}$ and thereby establishing $g(8)=45$.
For dimensions four through six, his results established the optimality
and uniqueness of previously known configurations; the constructions in
dimensions seven and eight were new. His classification does not extend
to all extremal sets in dimension eight.
The seven-dimensional value $29=\binom82+1$ already exceeds the simplex
benchmark by one, a phenomenon that reappears in dimension 23.

More recently, Bu, Lee, Sheng, Tsai, Yi, and
Yu~\cite{Bu} determined the maximum for $9\le d\le22$:
$g(d)=\binom{d+1}{2}$ for $9\le d\le21$, and $g(22)=275$.
Dimension 23 presents a further exceptional configuration.
Ge, Koolen, and Munemasa~\cite{Ge} constructed a two-distance set of
277 points with squared distances $4$ and $6$, exceeding
$\binom{24}{2}=276$. Yi~\cite[Corollary~8.6]{Yi} subsequently obtained
$g(23)\le299$. These results left the interval
\[
 277\le g(23)\le299.
\]

The distinction between spherical and general Euclidean configurations is
essential here. A set is spherical if all its points lie on a common sphere.
Barg and Yu~\cite[Theorem~1.1]{BargYu} proved, using semidefinite programming,
that the maximum size of a spherical two-distance set in $\mathbb R^{23}$
is 276. For later results covering a wider range of dimensions, see
Glazyrin and Yu~\cite{GlazyrinYu}. Hence the 277-point
construction is necessarily nonspherical: allowing points to leave a common
sphere increases the attainable cardinality. Our main result shows that
the increase is exactly one point.

\begin{theorem}\label{thm:main}
The maximum size of a two-distance set in $\mathbb R^{23}$ is 277.
\end{theorem}

Table~\ref{tab:known-maxima} records the exact values through dimension 23.
Before the present work, 23 was the smallest dimension for which $g(d)$
remained undetermined; see Yi~\cite[Introduction]{Yi}.
Theorem~\ref{thm:main} completes the determination of $g(d)$ for
$1\le d\le23$. To the best of our knowledge, no exact value of the
unrestricted Euclidean maximum $g(d)$ is currently known for any $d\ge24$,
so dimension 24 is now the smallest unresolved case.

\begin{table}[!htbp]
\centering
\caption{Exact maximum cardinalities of general Euclidean two-distance
sets through dimension 23, followed by the remaining open range.}
\label{tab:known-maxima}
\small
\setlength{\tabcolsep}{7pt}
\renewcommand{\arraystretch}{1.10}
\begin{tabular}{@{}rrl@{\hspace{2em}}rrl@{}}
\toprule
$d$ & $g(d)$ & Reference & $d$ & $g(d)$ & Reference \\
\midrule
1 & 3 & Elementary & 12 & 78 & Bu et al.~\cite{Bu} \\
2 & 5 & Kelly~\cite{Kelly} & 13 & 91 & Bu et al.~\cite{Bu} \\
3 & 6 & Croft~\cite{Croft} & 14 & 105 & Bu et al.~\cite{Bu} \\
4 & 10 & Lison\v{e}k~\cite{Lisonek} & 15 & 120 & Bu et al.~\cite{Bu} \\
5 & 16 & Lison\v{e}k~\cite{Lisonek} & 16 & 136 & Bu et al.~\cite{Bu} \\
6 & 27 & Lison\v{e}k~\cite{Lisonek} & 17 & 153 & Bu et al.~\cite{Bu} \\
7 & 29 & Lison\v{e}k~\cite{Lisonek} & 18 & 171 & Bu et al.~\cite{Bu} \\
8 & 45 & Lison\v{e}k~\cite{Lisonek} & 19 & 190 & Bu et al.~\cite{Bu} \\
9 & 45 & Bu et al.~\cite{Bu} & 20 & 210 & Bu et al.~\cite{Bu} \\
10 & 55 & Bu et al.~\cite{Bu} & 21 & 231 & Bu et al.~\cite{Bu} \\
11 & 66 & Bu et al.~\cite{Bu} & 22 & 275 & Bu et al.~\cite{Bu} \\
\midrule
\textbf{23} & $\mathbf{277}$ & \multicolumn{4}{l}{\textbf{This paper}, Theorem~\ref{thm:main}; construction in~\cite{Ge}} \\
\midrule
$\ge24$ & ? & \multicolumn{4}{l}{Exact values unknown to the best of our knowledge.} \\
\bottomrule
\end{tabular}
\par\smallskip
{\footnotesize\raggedright
The entries for $9\le d\le22$ follow from Bu et al.~\cite[Corollary~1.2]{Bu}.
For $d=23$, Ge, Koolen, and Munemasa~\cite{Ge} provide the 277-point
construction; the matching upper bound is proved here. The quantity $g(d)$
does not impose sphericity or full affine dimension.\par}
\end{table}

The upper bound follows from an arithmetic restriction on two-distance sets
with prescribed integral squared distances. This restriction applies in
every odd dimension. For odd integers $d\ge3$, define

\begin{equation}\label{eq:cd}
 c_d=\begin{cases}
 3,&d\equiv1\pmod8,\\
 2,&d\equiv3\pmod8,\\
 2,&d\equiv5\pmod8,\\
 1,&d\equiv7\pmod8.
 \end{cases}
\end{equation}
\begin{theorem}\label{thm:odd}
Let $d\ge3$ be odd, and let $a<b$ be positive integers satisfying
$ab\equiv2\pmod4$. If $X\subset\mathbb R^d$ and
$D(X)\subseteq\{2a,2b\}$, then
\[
 |X|\le\binom{d+1}{2}+c_d.
\]
In particular, for $d\equiv7\pmod8$,
\[
 |X|\le\binom{d+1}{2}+1.
\]
\end{theorem}

The congruence assumption controls the parity of a coefficient in the key
identity: $ab/2$ is an odd integer. For the normalization
$D(X)\subseteq\{2(k-1),2k\}$, it is equivalent to
$k\equiv2$ or $3\pmod4$. The Larman--Rogers--Seidel
theorem~\cite{LRS} makes this arithmetic restriction particularly effective
in dimension 23. Every two-distance set in that dimension with more than
49 points has squared-distance ratio $1:2$ or $2:3$, so a similarity
normalizes its squared distances to $\{2,4\}$ or $\{4,6\}$.
Both pairs satisfy the hypothesis of Theorem~\ref{thm:odd}.

We briefly describe the mechanism behind the bound. Under the arithmetic
hypotheses of Theorem~\ref{thm:odd}, write $n=|X|$ and translate a point
of $X$ to the origin. The integer span of the translated points is an
even integral lattice $L$, whose rank $r$ is the affine dimension of $X$.
Let $G$ be the Gram matrix of a lattice basis and put
$t=\operatorname{rank}_{\mathbb F_2}\overline G$, where $\mathbb F_2$
is the field with two elements and an overline denotes entrywise reduction
modulo two. Since $G$ has even diagonal, $\overline G$ represents an
alternating bilinear form: every vector has zero pairing with itself.
Such a form has even rank, so $t$ is even.

Integral affine relations among the points reduce to a binary vector space
$W$. The standard bilinear form restricted to $W$ is also alternating;
write $R$ for its rank. A quadratic identity encoding the two squared
distances gives the comparison
\[
 n-2(r+1)\le R\le2\left\lfloor\frac{\binom t2}{2}\right\rfloor.
\]
The lower bound comes from the dimension of the affine-relation space,
while the upper bound comes from its second moments on the nonsingular
part of $\overline G$. A further congruence shows that equality in the
lower bound forces $4\mid n$.

These two ingredients explain the sharp bound in dimension 23.
Here $t\le22$, so the rank comparison first yields $n\le278$.
If $n=278$, equality is forced in the lower rank bound, and hence
$4\mid278$, a contradiction. This divisibility obstruction supplies
the final step from 278 to 277 and also accounts for the dependence on
$d\pmod8$ in Theorem~\ref{thm:odd}.

The same argument yields information about configurations attaining the
bound. In dimension 23, the lattice must have rank 23 and its Gram matrix
must have rank 22 over $\mathbb F_2$. Moreover, the standard bilinear form
has rank one on the space $U$ of evaluation vectors of affine linear
functions on the reduced coordinates (Proposition~\ref{prop:extremal}).
These necessary conditions constrain a possible classification of extremal
configurations. Whether every 277-point configuration is similar to the
construction of Ge, Koolen, and Munemasa is not decided by the present argument.

An application concerns isosceles sets: finite point sets in which every
three distinct points determine at least two equal distances. Write
$\operatorname{iso}(d)$ for their maximum size in $\mathbb R^d$.
Yi's identity $\operatorname{iso}(23)=\max\{g(23),278\}$
\cite[Theorem~1.3]{Yi} gives the following consequence.
\begin{corollary}\label{cor:isosceles}
The maximum size of an isosceles set in $\mathbb R^{23}$ is 278.
\end{corollary}

Section~2 develops the integral and binary affine-relation spaces and
proves the rank and divisibility bounds. Section~3 derives the
odd-dimensional arithmetic bound. Section~4 proves
Theorem~\ref{thm:main} and Corollary~\ref{cor:isosceles}, and Section~5
establishes necessary conditions at the extremal size. Section~6 discusses
uniqueness and the distance-ratio classes outside the present arithmetic
hypothesis.

\section{An arithmetic rank and divisibility bound}\label{sec:arithmetic}
\subsection{Integral lattice and affine relations}\label{sec:lattice}
Fix positive integers $a<b$ with $ab\equiv2\pmod4$, and let
$X=\{x_1,\ldots,x_n\}$ be a nonempty finite set with squared distances
in $\{2a,2b\}$. An overline denotes the canonical reduction map
$\mathbb Z\to\mathbb F_2$, applied entrywise to vectors and matrices.

Translate so that $x_1=0$, and set
\[
 L=\sum_{i=1}^n\mathbb Zx_i,\qquad
 r=\dim_{\mathbb R}\operatorname{span}_{\mathbb R}X.
\]
The polarization identity gives
\[
 2\langle x_i,x_j\rangle
 =\|x_i\|^2+\|x_j\|^2-\|x_i-x_j\|^2\in2\mathbb Z.
\]
Thus the inner product of any two elements of $L$ is integral, and the squared
norm of every element of $L$ is an even integer. In particular, every nonzero
element of $L$ has norm at least $\sqrt2$. Hence $L$ is discrete and is an
even integral lattice of rank $r$.

Here integrality concerns all pairings $\langle u,v\rangle$ with $u,v\in L$,
whereas evenness concerns the squared norms $\langle u,u\rangle$.
The rank of a lattice is the number of vectors in a $\mathbb Z$-basis;
here it equals the affine dimension of $X$ because $0\in X$.

Choose a $\mathbb Z$-basis of $L$, let $z_i\in\mathbb Z^r$ be the coordinate
vector of $x_i$, and let $G$ be the Gram matrix of this basis. Then $G$ is an
integral symmetric matrix with even diagonal, $z_1=0$, and the vectors $z_i$
generate $\mathbb Z^r$. Define
\begin{equation}\label{eq:affine}
 P=\begin{pmatrix}1&\cdots&1\\z_1&\cdots&z_n\end{pmatrix},
 \qquad K=\ker(P:\mathbb Z^n\longrightarrow\mathbb Z^{r+1}).
\end{equation}
The map $P$ is surjective over $\mathbb Z$: its first column is
$(1,0,\ldots,0)^{\mathsf T}$, and subtracting this column from the other columns
gives generators of $\{0\}\times\mathbb Z^r$. In particular, $K$ consists of the
integral affine relations, that is,
\[
 K=\left\{c\in\mathbb Z^n:\sum_i c_i=0,\ \sum_i c_i z_i=0\right\}.
\]

Thus $P$ records the total coefficient and the first moment of a linear
combination of the points. The first row of $P$ imposes the zero-sum
condition that makes the relation affine.

For each $i$, put $q_i=\frac12 z_i^{\mathsf T}Gz_i\in\mathbb Z$.
For $c=(c_i)\in K$, define
\begin{equation}\label{eq:moments}
 C_c=\sum_{i=1}^n c_i z_i z_i^{\mathsf T},\qquad
 h_c=\sum_{i=1}^n c_iq_i=\frac12\operatorname{tr}(GC_c).
\end{equation}
The last equality follows from
$\operatorname{tr}(Gz_i z_i^{\mathsf T})=z_i^{\mathsf T}Gz_i$.
In particular, $h_c\in\mathbb Z$.

Here $\operatorname{tr}$ denotes the trace, the sum of the diagonal entries.
The matrix $C_c$ is the second-moment matrix of the relation $c$:
its $(j,k)$-entry is $\sum_i c_i z_{ij}z_{ik}$. The scalar $h_c$
measures this second moment through the lattice metric $G$.
 The matrix $C_c$ is symmetric with even
diagonal: writing $z_{ij}$ for the $j$-th coordinate of $z_i$, we have
\begin{equation}\label{eq:diag-even}
 (C_c)_{jj}=\sum_i c_i z_{ij}^2\equiv\sum_i c_i z_{ij}=0\pmod2.
\end{equation}

We will use an elementary trace congruence. For integral symmetric matrices
$A,B$ of the same size, both with even diagonal,
\begin{equation}\label{eq:trace}
 \frac12\operatorname{tr}(AB)
 =\frac12\sum_i A_{ii}B_{ii}+\sum_{i<j}A_{ij}B_{ij}
 \equiv\sum_{i<j}A_{ij}B_{ij}\pmod2.
\end{equation}
Here the diagonal products are multiples of four. In particular, the
half-trace is integral, and it is even if either $A$ or $B$ is entrywise even.

\begin{lemma}\label{lem:moment}
Let $\lambda=ab/2$, which is an odd integer. For every $c,c'\in K$,
\begin{equation}\label{eq:moment-identity}
 \frac12\operatorname{tr}(C_cGC_{c'}G)+h_ch_{c'}=\lambda c^{\mathsf T}c'.
\end{equation}
In particular, the half-trace in this identity is an integer.
\end{lemma}
\begin{proof}
Write $D=(u_{ij})_{ij}$, where
\[
 s_{ij}=z_i^{\mathsf T}Gz_j,\qquad
 u_{ij}=q_i+q_j-s_{ij}=\frac12\|x_i-x_j\|^2.
\]
For all $i,j$,
\begin{equation}\label{eq:distance-polynomial}
 (u_{ij}-a)(u_{ij}-b)=ab\,\delta_{ij}.
\end{equation}

Here $\delta_{ij}$ is the Kronecker delta: it equals one if $i=j$ and
zero otherwise. Thus the identity includes both the off-diagonal
distance condition and the zero diagonal $u_{ii}=0$.

Equivalently,
\[
 D\circ D-(a+b)D+abJ=abI,
\]
where $D\circ D$ is the entrywise square of $D$, $I$ is the identity matrix,
and $J=\mathbf1\mathbf1^{\mathsf T}$ with
$\mathbf1=(1,\ldots,1)^{\mathsf T}\in\mathbb Z^n$.

Since $c,c'\in K$, their coefficient sums and vector sums vanish. Thus
$c^{\mathsf T}Jc'=0$, and the expression for $u_{ij}$ gives
\[
 c^{\mathsf T}Dc'
 =h_c\sum_j c'_j+h_{c'}\sum_i c_i
 -\left(\sum_i c_i z_i\right)^{\mathsf T}G
  \left(\sum_j c'_j z_j\right)=0.
\]
Consequently,
\[
 c^{\mathsf T}(D\circ D)c'=ab\,c^{\mathsf T}c'.
\]
On the other hand, expanding the square and using the same affine relations,
we obtain
\begin{align*}
 c^{\mathsf T}(D\circ D)c'
 &=\sum_{i,j}c_i c'_j(q_i+q_j-s_{ij})^2\\
 &=2h_ch_{c'}+\sum_{i,j}c_i c'_j s_{ij}^2\\
 &=2h_ch_{c'}+\operatorname{tr}(C_cGC_{c'}G).
\end{align*}
In the second equality, the terms in $q_i^2,q_j^2$ vanish by the coefficient
sums, and the terms in $q_i s_{ij},q_j s_{ij}$ vanish by the vector sums.
For the last equality, use
\[
 \operatorname{tr}(z_i z_i^{\mathsf T}Gz_j z_j^{\mathsf T}G)
 =(z_i^{\mathsf T}Gz_j)(z_j^{\mathsf T}Gz_i)=s_{ij}^2,
\]
which follows from cyclicity of the trace and symmetry of $G$.
Comparing the two expressions for $c^{\mathsf T}(D\circ D)c'$ and dividing
by two gives \eqref{eq:moment-identity}. The half-trace is integral because
$\lambda,h_c,h_{c'}$ are integers.
\end{proof}

\subsection{Reduction modulo two}\label{sec:binary}
Set
\begin{equation}\label{eq:binary-spaces}
 W=\ker(\overline P:\mathbb F_2^n\longrightarrow\mathbb F_2^{r+1}),
 \qquad U=\operatorname{row}(\overline P)=W^\perp,
\end{equation}Here $\operatorname{row}(\overline P)$ is the span of the rows of
$\overline P$ over $\mathbb F_2$. All orthogonal complements of binary
subspaces are taken in $\mathbb F_2^n$ with respect to the standard
bilinear form
\[
 \langle u,v\rangle_2=u^{\mathsf T}v=\sum_{i=1}^n u_iv_i\in\mathbb F_2.
\]
In particular, $W^\perp$ consists of the vectors orthogonal to every
vector in $W$. The ambient form is nondegenerate, although its restriction
to a subspace may be degenerate. The space $W$ records affine relations
modulo two, whereas $U$ consists of the evaluation vectors
$(\alpha+\ell^{\mathsf T}\overline{z_i})_{i=1}^n$ of affine linear
functions, where $\alpha\in\mathbb F_2$ and $\ell\in\mathbb F_2^r$.
Surjectivity of $P$ over $\mathbb Z$ implies surjectivity of $\overline P$
over $\mathbb F_2$. Hence
\[
 \dim W=n-r-1,\qquad\dim U=r+1.
\]
For every $w\in W$, there exists $c\in K$ such that $\overline c=w$.
We call such a vector $c$ an integral lift of $w$. Indeed, choose
$c_0\in\mathbb Z^n$ with $\overline{c_0}=w$. Since $w\in W$, we have
$Pc_0=2v$ for some $v\in\mathbb Z^{r+1}$. By surjectivity of $P$ over
$\mathbb Z$, choose $e\in\mathbb Z^n$ with $Pe=v$.
Then $c=c_0-2e$ satisfies $Pc=0$ and $\overline c=w$.
Let $R$ be the rank of the standard bilinear form restricted to $W$.
This means the rank over $\mathbb F_2$ of the matrix
$(w_i^{\mathsf T}w_j)_{i,j}$ in any basis $(w_i)$ of $W$;
the value does not depend on the chosen basis.
Since $\overline{\mathbf1}\in U$, every $w\in W$ satisfies
\[
 w^{\mathsf T}w=\sum_i w_i^2=\sum_i w_i=w^{\mathsf T}\overline{\mathbf1}=0.
\]A bilinear form is called alternating if every vector has zero pairing
with itself. The displayed identity shows that the restricted form is
alternating. Such a form has even rank: its nonsingular part has a basis
in which its matrix is a direct sum of blocks
$\left(\begin{smallmatrix}0&1\\1&0\end{smallmatrix}\right)$.
Thus $R$ is even.

The radical of this restricted form, abbreviated to
$\operatorname{rad}(W)$, is
\[
 \operatorname{rad}(W)
 =\{w\in W:w^{\mathsf T}w'=0\text{ for all }w'\in W\}
 =W\cap W^\perp=W\cap U.
\]

Membership in the radical requires orthogonality to every vector in $W$.
The weaker condition $w^{\mathsf T}w=0$ already holds for all $w\in W$.
In a basis of $W$, the radical corresponds to the null space of the
matrix of the restricted form. Consequently,
$R=\dim W-\dim\operatorname{rad}(W)$.

Since $\dim(W\cap U)\le\dim U$, we obtain
\begin{equation}\label{eq:rank-lower}
 R=\dim W-\dim(W\cap U)
 =n-r-1-\dim(W\cap U)\ge n-2(r+1).
\end{equation}
In characteristic two, a matrix represents an alternating bilinear form
exactly when it is symmetric with zero diagonal. Since $G$ is symmetric
with even diagonal, $\overline G$ has this property. Put
\[
 t=\operatorname{rank}_{\mathbb F_2}\overline G.
\]

This binary rank $t$ may be smaller than the real rank $r$ of $G$.
The quantities $t$ and $R$ are ranks of different bilinear forms.

Since $\overline G$ is alternating, its rank $t$ is even. We next obtain an upper bound for $R$ in terms of $t$,
using the quadratic-moment identity \eqref{eq:moment-identity}.

\begin{lemma}\label{lem:rank-upper}
With the notation above,
\begin{equation}\label{eq:rank-upper}
 R\le2\left\lfloor\frac{\binom t2}{2}\right\rfloor.
\end{equation}
\end{lemma}
\begin{proof}
It suffices to prove $R\le\binom t2$, since $R$ is even. Choose a basis
of $\mathbb F_2^r$ whose last $r-t$ vectors span $\ker\overline G$.
The corresponding change-of-basis matrix $S\in GL_r(\mathbb F_2)$ is a product
of elementary matrices for coordinate interchanges and additions.
These elementary matrices lift to unimodular integral matrices, so there
exists $Q\in GL_r(\mathbb Z)$ with $\overline Q=S$.

Here $GL_r(\mathbb F_2)$ is the group of invertible $r\times r$ matrices
over $\mathbb F_2$, and $GL_r(\mathbb Z)$ consists of the unimodular
integer matrices, those with determinant $\pm1$. Unimodularity ensures
that the change of basis preserves the lattice itself.

Replacing $G$ by $Q^{\mathsf T}GQ$ and each $z_i$ by $Q^{-1}z_i$ leaves
$K,W,U$ unchanged: it replaces $P$ by $\operatorname{diag}(1,Q^{-1})P$.
We may therefore assume that
\[
 \overline G=\begin{pmatrix}H&0\\0&0\end{pmatrix},
\]
where $H$ is an invertible $t\times t$ alternating matrix.
Let
\[
 \mathcal A_t=\operatorname{Alt}_t(\mathbb F_2)
 :=\{A\in M_t(\mathbb F_2):A^{\mathsf T}=A,\ A_{ii}=0\text{ for all }i\},
\]
where $M_t(\mathbb F_2)$ is the space of all $t\times t$ matrices over
$\mathbb F_2$. Thus $\operatorname{Alt}_t(\mathbb F_2)$ is the vector
space of matrices representing alternating bilinear forms. Its entries
strictly above the diagonal can be chosen freely, the entries below the
diagonal are determined by symmetry, and the diagonal is zero. Hence
$\dim\mathcal A_t=\binom t2$. For any $w\in W$ and an integral lift
$c\in K$, we have
\[
 \overline{C_c}=\sum_{i=1}^n w_i\overline{z_i}\,\overline{z_i}^{\mathsf T}.
\]
This matrix is alternating by \eqref{eq:diag-even}, and the right-hand side
depends linearly on $w$, independently of the lift. Define the linear map
\[
 T:W\longrightarrow\mathcal A_t
\]
by letting $T(w)$ be the upper-left $t\times t$ block of $\overline{C_c}$.
The reason for retaining this block is that the remaining entries do not
contribute to either term on the left-hand side of \eqref{eq:moment-identity}
modulo two, as the following argument shows.

By \eqref{eq:rank-lower} and rank-nullity, to prove $R\le\operatorname{rank}T$
it suffices to show that
\begin{equation}\label{eq:kernel}
 \ker T\subseteq W\cap U.
\end{equation}
Let $w\in\ker T$, and choose an integral lift $c\in K$. In block form,
we have
\[
 \overline{C_c}=\begin{pmatrix}0&B\\B^{\mathsf T}&C\end{pmatrix},
 \qquad\overline G\,\overline{C_c}\,\overline G=0.
\]
Thus $GC_cG$ is symmetric and entrywise even. Moreover, by \eqref{eq:trace},
\[
 h_c=\frac12\operatorname{tr}(GC_c)
 \equiv\sum_{i<j}G_{ij}(C_c)_{ij}\equiv0\pmod2,
\]
since $(C_c)_{ij}$ is even when $i,j\le t$, and $G_{ij}$ is even otherwise.

For any $w'\in W$, choose an integral lift $c'\in K$. The matrix $GC_cG$
is symmetric and entrywise even, while $C_{c'}$ is symmetric with even
diagonal. Applying \eqref{eq:trace} again and using cyclicity of the trace,
we obtain
\[
 \frac12\operatorname{tr}(C_cGC_{c'}G)
 =\frac12\operatorname{tr}((GC_cG)C_{c'})\equiv0\pmod2.
\]
Both terms on the left-hand side of \eqref{eq:moment-identity} are therefore
even. Since $\lambda$ is odd, reducing that identity modulo two gives
$w^{\mathsf T}w'=0$. As $w'$ was arbitrary,
$w\in W\cap W^\perp=W\cap U$, proving \eqref{eq:kernel}.

Thus a relation whose retained second moment vanishes lies in the radical
of the restricted form. The containment $\ker T\subseteq\operatorname{rad}(W)$
connects the dimension of $\mathcal A_t$ to the rank $R$.

Consequently,
\[
 R=\dim W-\dim(W\cap U)
 \le\dim W-\dim\ker T=\operatorname{rank}T
 \le\dim\mathcal A_t=\binom t2.
\]
\end{proof}

\subsection{The divisibility condition at equality}\label{sec:divisibility}
\begin{lemma}\label{lem:divisibility}
If equality holds in \eqref{eq:rank-lower}, then $4\mid n$.
\end{lemma}
\begin{proof}
Equality means $\dim(W\cap U)=\dim U$, so $U\subseteq W$.
Since $U=\operatorname{row}(\overline P)$ and $W=\ker\overline P$,
this implies
\begin{equation}\label{eq:ppzero}
 \overline P\,\overline P^{\mathsf T}=0.
\end{equation}
In particular, $\overline{\mathbf1}\in U\subseteq W$. Choose an integral lift
$c\in K$ of $\overline{\mathbf1}$, so that every $c_i$ is odd. By the definition of $P$,
\[
 \overline P\,\overline P^{\mathsf T}
 =\begin{pmatrix}
 \overline n&\sum_i\overline{z_i}^{\mathsf T}\\
 \sum_i\overline{z_i}&\sum_i\overline{z_i}\,\overline{z_i}^{\mathsf T}
 \end{pmatrix}.
\]
Its bottom-right block, together with $\overline{c_i}=1$ for all $i$, gives
\[
 \overline{C_c}=\sum_i\overline{z_i}\,\overline{z_i}^{\mathsf T}=0.
\]
Thus $C_c$ is entrywise even. By \eqref{eq:trace},
$h_c=\frac12\operatorname{tr}(GC_c)\equiv0\pmod2$.

Write $C_c=2B$, where $B$ is an integral symmetric matrix.
Taking $c'=c$ in \eqref{eq:moment-identity} gives
\begin{equation}\label{eq:mod-four}
 \lambda\sum_{i=1}^n c_i^2=2\operatorname{tr}((BG)^2)+h_c^2.
\end{equation}
For any integral square matrix $M$,
\[
 \operatorname{tr}(M^2)=\sum_iM_{ii}^2+2\sum_{i<j}M_{ij}M_{ji}
 \equiv\operatorname{tr}(M)\pmod2.
\]
Applying this to $M=BG$, we obtain
\[
 \operatorname{tr}((BG)^2)\equiv\operatorname{tr}(BG)=h_c\equiv0\pmod2.
\]
Hence the right-hand side of \eqref{eq:mod-four} is divisible by four.
Since every $c_i$ is odd, its left-hand side is congruent to $\lambda n$
modulo four. As $\lambda$ is odd, we conclude that $4\mid n$.
\end{proof}

We collect the preceding conclusions in the form used below.

\begin{theorem}\label{thm:rank}
Let $X$ be a nonempty finite set with squared distances in $\{2a,2b\}$,
where $a<b$ are positive integers and $ab\equiv2\pmod4$. Let $r$ be its
affine dimension, $G$ the Gram matrix of a $\mathbb Z$-basis of the lattice
$L$ defined in Section~\ref{sec:lattice}, and
$t=\operatorname{rank}_{\mathbb F_2}\overline G$.
With $W$ as in \eqref{eq:binary-spaces}, the rank $R$ of the restricted
standard bilinear form is even and satisfies
\[
 n-2(r+1)\le R\le2\left\lfloor\frac{\binom t2}{2}\right\rfloor,
 \qquad n=|X|.
\]
If $R=n-2(r+1)$, then $4\mid n$.
\end{theorem}

\section{Bounds in odd dimensions}\label{sec:odd}
\begin{proof}[Proof of Theorem~\ref{thm:odd}]
The assertion is immediate for an empty set. For a nonempty set, use the
notation of Section~\ref{sec:arithmetic} and write
\[
 B_d=\binom{d+1}{2},\qquad q=\binom{d-1}{2},\qquad
 \delta=q\bmod2\in\{0,1\}.
\]
Since $t$ is even and $t\le r\le d$, we have $t\le d-1$.
Theorem~\ref{thm:rank} therefore implies
\begin{equation}\label{eq:chain}
 n-2(d+1)\le n-2(r+1)\le R\le q-\delta.
\end{equation}
As $2(d+1)+q=B_d+3$, this gives
\[
 n\le A:=B_d+3-\delta.
\]
Equality $n=A$ entails equality in the lower rank bound in \eqref{eq:chain},
and hence $4\mid A$ by Theorem~\ref{thm:rank}.
Consequently the upper bound is $A$ when $A\equiv0\pmod4$, and $A-1$
otherwise. Substituting the congruence classes of $d$ as in
Table~\ref{tab:odd} gives exactly the four values in \eqref{eq:cd}.
\end{proof}

\begin{table}[htbp]
\centering
\caption{The odd-dimensional bound for $D(X)\subseteq\{2a,2b\}$,
$ab\equiv2\pmod4$. Here $B_d=\binom{d+1}{2}$.}
\label{tab:odd}
\begin{tabular}{ccccc}
\toprule
$d\bmod8$&$B_d\bmod4$&$\delta$&$A\bmod4$&Upper bound\\
\midrule
1&1&0&0&$B_d+3$\\
3&2&1&0&$B_d+2$\\
5&3&0&2&$B_d+2$\\
7&0&1&2&$B_d+1$\\
\bottomrule
\end{tabular}
\end{table}

\section{The maximum in dimension 23}\label{sec:dimension23}
\begin{lemma}\label{lem:ratios}
Let $X\subset\mathbb R^{23}$ be a two-distance set with more than 49 points.
Then its squared-distance ratio is $1:2$ or $2:3$.
\end{lemma}
\begin{proof}
An equidistant set in $\mathbb R^{23}$ has at most 24 points, so there are
two distinct squared distances $\alpha<\beta$. By the Larman--Rogers--Seidel
theorem~\cite{LRS}, if a two-distance set in $\mathbb R^d$ has more than
$2d+3$ points, then
\[
 \frac\alpha\beta=\frac{k-1}{k},\qquad
 2\le k\le\frac{1+\sqrt{2d}}2,\qquad k\in\mathbb Z.
\]
For $d=23$, the upper bound on $k$ is less than 4.
Thus $k=2$ or 3, giving the two stated ratios.
\end{proof}

\begin{proof}[Proof of Theorem~\ref{thm:main}]
Let $X\subset\mathbb R^{23}$ be any two-distance set, and put $n=|X|$.
If $n\le49$, then $n\le277$. If $n>49$, Lemma~\ref{lem:ratios} allows us
to normalize the squared distances by a similarity to $\{2,4\}$ or $\{4,6\}$.
The corresponding pairs $(a,b)=(1,2)$ and $(2,3)$ both satisfy
$ab\equiv2\pmod4$. Since $23\equiv7\pmod8$, applying Theorem~\ref{thm:odd}
to $X$ gives
\[
 n\le\binom{24}{2}+1=277.
\]
The construction of Ge, Koolen, and Munemasa~\cite[Theorem~1]{Ge}
attains 277 points in $\mathbb R^{23}$. Therefore $g(23)=277$.
\end{proof}

\begin{proof}[Proof of Corollary~\ref{cor:isosceles}]
By Yi~\cite[Theorem~1.3]{Yi},
$\operatorname{iso}(23)=\max\{g(23),278\}$.
Applying Theorem~\ref{thm:main} gives $\operatorname{iso}(23)=278$.
\end{proof}

\section{Necessary conditions at the extremal size}\label{sec:extremal}
The rank argument also constrains configurations attaining the bound in
the congruence class $d\equiv7\pmod8$.

\begin{proposition}\label{prop:extremal}
Let $d\ge7$, $d\equiv7\pmod8$, and let
\[
 n=\binom{d+1}{2}+1.
\]
Suppose $X=\{x_1,\ldots,x_n\}\subset\mathbb R^d$ has squared distances in
$\{2a,2b\}$, where $a<b$ are positive integers and $ab\equiv2\pmod4$.
Use the notation of Section~\ref{sec:arithmetic}. Then
\[
 r=d,\qquad t=d-1,\qquad R=\binom{d-1}{2}-1.
\]
Moreover, with $D_0=U\cap W$,
\[
 \dim D_0=d,\qquad U=\langle\overline{\mathbf1}\rangle\oplus D_0,
\]where $\langle\overline{\mathbf1}\rangle$ denotes the span of the binary
all-one vector. The direct sum means that every element of $U$ has a
unique expression $\alpha\overline{\mathbf1}+v$ with
$\alpha\in\mathbb F_2$ and $v\in D_0$; its two summands are orthogonal
with respect to the standard bilinear form. The restricted form on $U$
has rank one, and $D_0$ is a self-orthogonal binary linear code of length
$n$ and dimension $d$. That is, $D_0$ is a $d$-dimensional subspace of
$\mathbb F_2^n$ satisfying $u^{\mathsf T}v=0$ for every $u,v\in D_0$,
or equivalently $D_0\subseteq D_0^\perp$.
If $s=\sum_i\overline{z_i}\in\mathbb F_2^d$, then
\begin{equation}\label{eq:rank-one}
 \sum_{i=1}^n\overline{z_i}\,\overline{z_i}^{\mathsf T}=ss^{\mathsf T}.
\end{equation}
\end{proposition}
\begin{proof}
Put $q=\binom{d-1}{2}$. Since $d\equiv7\pmod8$, $q$ is odd and $n$ is odd.
As $t$ is even and $t\le r\le d$, we have $t\le d-1$.
Theorem~\ref{thm:rank} gives
\[
 q-2+2(d-r)=n-2(r+1)\le R\le q-1.
\]
Since $R$ is even and $r\le d$, we obtain $R=q-1$. The lower bound then
yields $0\le2(d-r)\le1$, so $r=d$. Moreover,
\[
 \binom{d-3}{2}<q-1=R\le\binom t2.
\]
It follows that $t>d-3$, and since $t$ is even and $t\le d-1$,
we have $t=d-1$.

By \eqref{eq:rank-lower},
\[
 \dim D_0=\dim W-R=n-d-1-(q-1)=d.
\]
The radical of the restricted form on $U$ is
$U\cap U^\perp=U\cap W=D_0$. Since $\dim U=d+1$, this form has rank one.
Also, $\overline{\mathbf1}\in U$ and
$\overline{\mathbf1}^{\mathsf T}\overline{\mathbf1}=\overline n=1$, so $\overline{\mathbf1}\notin D_0$.
Thus $U=\langle\overline{\mathbf1}\rangle\oplus D_0$, and the sum is orthogonal
because $D_0$ is the radical of the form on $U$. In particular,
$D_0\subseteq D_0^\perp$, which proves the self-orthogonality assertion.

Finally, the rows of $\overline P$ form a basis of $U$, so their Gram
matrix $\overline P\,\overline P^{\mathsf T}$ has rank one. In block form,
\[
 \overline P\,\overline P^{\mathsf T}
 =\begin{pmatrix}1&s^{\mathsf T}\\
 s&\sum_i\overline{z_i}\,\overline{z_i}^{\mathsf T}\end{pmatrix}.
\]
Since the top-left entry is one and the matrix has rank one, every column
is a multiple of its first column, with multiplier given by its top entry.
Consequently,
\[
 \overline P\,\overline P^{\mathsf T}
 =\begin{pmatrix}1\\s\end{pmatrix}
 \begin{pmatrix}1&s^{\mathsf T}\end{pmatrix}.
\]
Comparing the bottom-right blocks gives \eqref{eq:rank-one}.
\end{proof}

\begin{corollary}\label{cor:binary23}
Let $X\subset\mathbb R^{23}$ be a two-distance set with 277 points.
After normalizing its squared distances to $\{2,4\}$ or $\{4,6\}$,
the lattice $L$ and the binary spaces satisfy
\[
 \operatorname{rank}_{\mathbb Z}L=23,\qquad
 \operatorname{rank}_{\mathbb F_2}\overline G=22,\qquad R=230,
\]
and
\[
 \dim W=253,\qquad\dim U=24,\qquad\dim(U\cap W)=23.
\]
\end{corollary}
\begin{proof}
The normalization follows from Lemma~\ref{lem:ratios}.
Both normalized distance pairs satisfy the arithmetic hypothesis,
so Proposition~\ref{prop:extremal} applies with $d=23$.
\end{proof}

Two further restrictions follow from known results.

\begin{corollary}\label{cor:ratio23}
Every two-distance set of size 277 in $\mathbb R^{23}$ is nonspherical
and has squared-distance ratio $2:3$.
\end{corollary}
\begin{proof}
For squared-distance ratio $1:2$, the theorem of Bu et
al.~\cite[Theorem~1.1]{Bu} gives the upper bound $\binom{24}{2}=276$.
Lemma~\ref{lem:ratios} therefore leaves only the ratio $2:3$.
The spherical upper bound in dimension 23 is 276 by Barg and
Yu~\cite[Theorem~1.1]{BargYu}, so $X$ cannot be spherical.
\end{proof}

The two additional results used in Corollary~\ref{cor:ratio23} are needed
only to sharpen the description of extremal configurations, not for the
proof of the maximum cardinality or for the binary rank conditions
in Corollary~\ref{cor:binary23}.

\section{Further questions}\label{sec:questions}
Theorem~\ref{thm:main} determines the cardinality in dimension 23.
Our proof does not decide whether every extremal configuration is similar
to the construction in~\cite{Ge}. Proposition~\ref{prop:extremal} supplies
constraints on the lattice $L$ and on its binary affine coordinates that
may be useful in such a classification. In particular, any candidate
must realize both a Gram matrix of binary rank 22 and the rank-one
identity \eqref{eq:rank-one}.

The other question suggested by Theorem~\ref{thm:odd} concerns its
arithmetic scope. The hypothesis $ab\equiv2\pmod4$ ensures that the
coefficient of $c^{\mathsf T}c'$ in \eqref{eq:moment-identity} is a unit
modulo two. When this coefficient is even, the present rank comparison
no longer applies. It would be useful to find corresponding obstructions
for the remaining distance-ratio classes, and to determine when the
bounds in Table~\ref{tab:odd} can be attained.

\section*{Declaration of generative AI and AI-assisted technologies in the manuscript preparation process}
ChatGPT (OpenAI) was used to assist with English drafting, organization
of the exposition, literature searches, the development and checking
of arithmetic consequences, and auxiliary exact computations.
The proofs are presented explicitly in the manuscript.
Responsibility for the mathematical claims, references, and final text
rests with the authors.

\clearpage


\begin{thebibliography}{13}
\bibitem{Blokhuis}
A.~Blokhuis, A new upper bound for the cardinality of 2-distance sets in
Euclidean space, in: M.~Rosenfeld, J.~Zaks (Eds.), \emph{Convexity and Graph
Theory}, Annals of Discrete Mathematics, vol.~20, North-Holland,
Amsterdam, 1984, pp.~65--66.

\bibitem{Bu}
B.~Bu, C.-Y.~Lee, Y.-H.~Sheng, M.-T.~Tsai, H.~Yi, W.-H.~Yu,
Johnson optimality and uniqueness for distance ratio $1:\sqrt2$,
arXiv:2610.40367, 2026.
\url{https://arxiv.org/abs/2610.40367}.

\bibitem{Ge}
H.-J.~Ge, J.~Koolen, A.~Munemasa, A 2-distance set with 277 points in the
Euclidean space of dimension 23, \emph{Discrete Comput. Geom.}
\textbf{76} (2026), 1679--1686.
\url{https://doi.org/10.1007/s00454-026-00843-9}.

\bibitem{GlazyrinYu}
A.~Glazyrin, W.-H.~Yu, Upper bounds for $s$-distance sets and equiangular
lines, \emph{Adv. Math.} \textbf{330} (2018), 810--833.
\url{https://doi.org/10.1016/j.aim.2018.03.024}.

\bibitem{LRS}
D.~G.~Larman, C.~A.~Rogers, J.~J.~Seidel, On two-distance sets in Euclidean
space, \emph{Bull. Lond. Math. Soc.} \textbf{9} (1977), no.~3, 261--267.
\url{https://doi.org/10.1112/blms/9.3.261}.

\bibitem{Lisonek}
P.~Lison\v{e}k, New maximal two-distance sets, \emph{J. Combin. Theory Ser. A}
\textbf{77} (1997), no.~2, 318--338.
\url{https://doi.org/10.1006/jcta.1997.2749}.

\bibitem{Yi}
H.~Yi, Isosceles sets and two-distance sets in Euclidean space,
arXiv:2611.05421v2, 2026.
\url{https://arxiv.org/abs/2611.05421v2}.
\bibitem{BargYu}
A.~Barg, W.-H.~Yu, New bounds for spherical two-distance sets,
\emph{Experimental Mathematics} \textbf{22} (2013), no.~2, 187--194.
\url{https://doi.org/10.1080/10586458.2013.767725}.

\bibitem{Erdos}
P.~Erd\H{o}s, Problem E735, \emph{Amer. Math. Monthly}
\textbf{53} (1946), no.~7, 394.
\url{https://www.jstor.org/stable/2305860}.

\bibitem{Kelly}
P.~Erd\H{o}s, L.~M.~Kelly, Isosceles $n$-points (solution to Problem E735),
\emph{Amer. Math. Monthly} \textbf{54} (1947), no.~4, 227--229.
\url{https://doi.org/10.2307/2304710}.

\bibitem{Croft}
H.~T.~Croft, 9-point and 7-point configurations in 3-space,
\emph{Proc. Lond. Math. Soc.} (3) \textbf{12} (1962), 400--424.
\url{https://doi.org/10.1112/plms/s3-12.1.400}.
Corrigendum, ibid.\ (3) \textbf{13} (1963), 384.
\url{https://doi.org/10.1112/plms/s3-13.1.384-s}.

\bibitem{EinhornSchoenbergI}
S.~J.~Einhorn, I.~J.~Schoenberg, On Euclidean sets having only two distances
between points.~I, \emph{Indag. Math.} \textbf{28} (1966), 479--488.
\url{https://doi.org/10.1016/S1385-7258(66)50054-3}.

\bibitem{EinhornSchoenbergII}
S.~J.~Einhorn, I.~J.~Schoenberg, On Euclidean sets having only two distances
between points.~II, \emph{Indag. Math.} \textbf{28} (1966), 489--504.
\url{https://doi.org/10.1016/S1385-7258(66)50055-5}.
\end{thebibliography}
\end{document}